\documentclass[11pt,a4paper,reqno]{amsart}
\usepackage{mathtools,amssymb,amsthm,enumerate,needspace}
\usepackage[margin=25mm,top=29mm,bottom=30mm]{geometry}
\usepackage[hidelinks]{hyperref}
\hypersetup{pdftitle={Vertex stabilizers of half-arc-transitive graphs},
  pdfauthor={Zhishuo Zhang}}
\newcommand{\Aut}{\mathrm{Aut}}
\newcommand{\Z}{\mathbb Z}
\newtheorem{theorem}{Theorem}[section]
\newtheorem{corollary}[theorem]{Corollary}
\newtheorem{lemma}[theorem]{Lemma}
\newtheorem*{britton}{Britton's lemma}
\newcommand{\Cos}{\mathrm{Cos}}
\theoremstyle{definition}
\newtheorem{example}[theorem]{Example}

\title{Vertex stabilizers of half-arc-transitive graphs}

\author[J.~Xie]{Jin-Hua Xie}
\address{School of Mathematics and Statistics, Hainan Normal University, Haikou, P.~R.~China}
\email{jinhuaxie@hainnu.edu.cn}

\author[Z.~Zhang]{Zhishuo Zhang}
\address{School of Mathematics and Statistics, Hainan University, Haikou, P. R. China}
\email{zhishuozhang@hainanu.edu.cn}

\date{}
\subjclass[2020]{05C25, 20B25, 20E06}
\keywords{Half-arc-transitive graph, vertex stabilizer, HNN extension, regular cover}

\begin{document}
\begin{abstract}
Let $k\geq 2$ be an integer. We prove that a finite group $H$ occurs as a vertex stabilizer of a finite connected $2k$-valent half-arc-transitive graph if and only if there exist subgroups $A$ and $B$ of $H$ of index $k$ and an isomorphism $\varphi\colon A\to B$ such that $N=1$ whenever $N\leq A$, $N\unlhd H$ and $N^\varphi=N$. For $k=2$, this recovers Zhou's characterization of the vertex stabilizers as the nontrivial concentric groups. Surprisingly, if we allow the valency to vary, every nontrivial finite group $H$ occurs as a vertex stabilizer of a finite connected half-arc-transitive graph. The maximum possible valency for a given $H$ is $2|H|$. For each choice of $A$, $B$ and $\varphi$ satisfying the above condition, we construct such graphs of valency $2k$ and arbitrarily large girth. Our proof uses the residual finiteness of HNN extensions of finite groups and relies crucially on Spiga's recent theorem on regular covers.
\end{abstract}
\maketitle

\section{Introduction}

Throughout this paper, graphs are finite, simple and undirected. We denote by $V(\Gamma)$, $E(\Gamma)$ and $A(\Gamma)$ the vertex set, edge set and arc set of a graph $\Gamma$, respectively, where an \emph{arc} is an ordered pair of adjacent vertices. For $v\in V(\Gamma)$, let $\Gamma(v)$ denote the set of neighbours of $v$. We write $\Aut(\Gamma)$ for the full automorphism group of $\Gamma$. A subgroup $G$ of $\Aut(\Gamma)$ is said to be \emph{half-arc-transitive} on $\Gamma$ if it is transitive on both $V(\Gamma)$ and $E(\Gamma)$ but intransitive on $A(\Gamma)$. We say that $\Gamma$ is \emph{half-arc-transitive} if $\Aut(\Gamma)$ is half-arc-transitive on $\Gamma$.

In 1966, Tutte~\cite{T} observed that half-arc-transitive graphs have even valency and asked whether such graphs exist. In 1970, Bouwer~\cite{Bo} constructed a $2k$-valent half-arc-transitive graph for each $k\geq 2$. Since then, half-arc-transitive graphs have attracted considerable attention. For a survey of the early work and an account of subsequent developments, we refer the reader to Maru\v{s}i\v{c}~\cite{M98} and Conder, Poto\v{c}nik and \v{S}parl~\cite{CPS}, respectively.

One line of research on connected half-arc-transitive graphs aims to determine which groups can occur as vertex stabilizers for a given valency. Most work in this direction has focused on valency $4$, the smallest possible valency. Maru\v{s}i\v{c} and Nedela~\cite{MN} initiated the study of this case in 2001. After more than two decades of work by many researchers, Zhou~\cite[Theorem~1.2]{Z} completed the classification in 2025 by proving that these vertex stabilizers are precisely the nontrivial \emph{concentric groups}. For the history, see~\cite{SX,XZZ,Z} and the references therein.

For higher valencies, however, the problem of determining vertex stabilizers has received far less attention than for valency $4$. For related results, see~\cite{NS,RS}.

In this paper, we characterize the vertex stabilizers of connected half-arc-transitive graphs of arbitrary even valency at least $4$. Let $k\geq 2$ be an integer. Extending the terminology of~\cite{XZZ}, we call $H$ a \emph{$2k$-HAT-stabilizer} if $H\cong\Aut(\Gamma)_v$ for some connected $2k$-valent half-arc-transitive graph $\Gamma$ and some $v\in V(\Gamma)$.

\Needspace*{9\baselineskip}
\begin{theorem}\label{thm:main}
Let $k\geq 2$ be an integer and let $H$ be a finite group. Then the following statements are equivalent.
\begin{enumerate}[\rm (a)]
\item $H$ is a $2k$-HAT-stabilizer.
\item There exist a connected $2k$-valent graph $\Gamma$ and a half-arc-transitive subgroup $G$ of $\Aut(\Gamma)$ such that $G_v\cong H$ for some $v\in V(\Gamma)$.
\item There exist subgroups $A$ and $B$ of $H$ of index $k$ and an isomorphism $\varphi\colon A\to B$ such that $N=1$ whenever $N\leq A$, $N\unlhd H$ and $N^\varphi=N$.
\end{enumerate}
\end{theorem}

For $k=2$, Maru\v{s}i\v{c} and Nedela~\cite[Theorem~1.1 and Corollary~7.4]{MN} characterized the groups in {\rm (b)} as the nontrivial concentric groups, all of which are $2$-groups~\cite[Section~5]{MN}. Thus the equivalence of {\rm (a)} and {\rm (b)} recovers Zhou's theorem~\cite[Theorem~1.2]{Z}.

Surprisingly, if we place no restriction on the valency, Theorem~\ref{thm:main} yields the following result.

\begin{theorem}\label{thm:every-group}
Every nontrivial finite group occurs as a vertex stabilizer of some connected half-arc-transitive graph.
\end{theorem}

We deduce the implication (c)$\Rightarrow$(a) in Theorem~\ref{thm:main} from Theorem~\ref{thm:realization}, which also allows us to prescribe the stabilizers of two consecutive arcs and the isomorphism between them.

Suppose that $G$ acts half-arc-transitively on a connected $2k$-valent graph $\Gamma$. Let $v\in V(\Gamma)$ and $x\in G$ with $v^x\in\Gamma(v)$. Then $v^{x^{-1}}$ and $v^x$ lie in distinct $G_v$-orbits of length $k$ (see Section~\ref{subsec:cosets}). Thus the stabilizers of the arcs $(v^{x^{-1}},v)$ and $(v,v^x)$ have index $k$ in $G_v$, and conjugation by $x$ maps $G_{v,v^{x^{-1}}}$ onto $G_{v,v^x}$. Now let $H$, $A$, $B$ and $\varphi$ be as in Theorem~\textup{\ref{thm:main}(c)}. We construct such a graph $\Gamma$ with $G=\Aut(\Gamma)$ and choose $v$ and $x$ so that an isomorphism $H\to G_v$ maps $A$ onto $G_{v,v^{x^{-1}}}$ and $B$ onto $G_{v,v^x}$. Under the same isomorphism, $\varphi$ corresponds to conjugation by $x$. Moreover, $\Gamma$ can be chosen to have arbitrarily large girth, where the \emph{girth} of a graph containing a cycle is the length of a shortest cycle.

\begin{theorem}\label{thm:realization}
Let $k$, $H$, $A$, $B$ and $\varphi$ be as in Theorem~\textup{\ref{thm:main}(c)}. For each integer $g\geq 3$, there exists a connected $2k$-valent half-arc-transitive graph $\Gamma$ of girth greater than $g$ with the following property. Writing $X=\Aut(\Gamma)$, there exist a vertex $v$ of $\Gamma$, an element $x\in X$ taking $v$ to a neighbour of $v$, and an isomorphism $\theta\colon H\to X_v$ such that
\begin{equation}\label{eq:realization}
 \theta(A)=X_{v,v^{x^{-1}}},\qquad \theta(B)=X_{v,v^x},\qquad
 x^{-1}\theta(a)x=\theta(a^\varphi)\quad\text{for each }a\in A.
\end{equation}
\end{theorem}

\Needspace*{7\baselineskip}
\medskip
The following corollary gives the maximum possible valency for each $H$ in Theorem~\ref{thm:every-group}.

\begin{corollary}\label{cor:all-groups}
Let $H$ be a nontrivial finite group. Among all connected half-arc-transitive graphs with vertex stabilizer isomorphic to $H$, the maximum valency is $2|H|$. Moreover, this maximum is attained by graphs of arbitrarily large girth in which the stabilizer of a vertex $v$ acts regularly on each of its two orbits on the neighbourhood of $v$.
\end{corollary}

For a nontrivial cyclic group $H$, the valency $2|H|$ is the only possibility. Indeed, if $H$ is a $2k$-HAT-stabilizer, then $A=B$ in Theorem~\textup{\ref{thm:main}(c)} by the uniqueness of the subgroup of index $k$. Since $A$ is normal in $H$ and $A^\varphi=B=A$, we have $A=1$ and hence $k=|H|$. For each $k\geq 2$ and $g\geq 3$, Nedela and \v{S}ir\'a\v{n}~\cite[Theorem~1.1]{NS} constructed infinitely many connected $2k$-valent half-arc-transitive graphs of girth exactly $g$ with vertex stabilizer $C_k$.

The main difficulty lies in proving Theorem~\ref{thm:realization}. Using the residual finiteness of an HNN extension, we construct a coset graph $\Sigma$ with a half-arc-transitive group $G$ having the prescribed stabilizers. However, $G$ may be a proper subgroup of $\Aut(\Sigma)$. Only with Spiga's deep new covering theorem~\cite[Theorem~1.1]{S} were we able to complete the proof. It yields a connected regular cover of $\Sigma$ whose full automorphism group is precisely the lift of $G$. In this sense, we regard the main results of this paper as a by-product of Spiga's theorem.

After the preliminaries in Section~\ref{sec:prelim}, we prove the main results in Section~\ref{sec:proof} and consider which pairs of transitive actions a vertex stabilizer can induce on its two neighbourhood orbits.

\Needspace*{10\baselineskip}
\section{Preliminaries}\label{sec:prelim}

\subsection{HNN extensions}
For a detailed treatment of HNN extensions, we refer the reader to Lyndon and Schupp~\cite[Chapter~IV, Section~2, pp.~178--187]{LS}.

Let $H$ be a group, let $A$ and $B$ be subgroups of $H$ and let $\varphi\colon A\to B$ be an isomorphism. The \emph{HNN extension} of $H$ with respect to $\varphi$ is the group
\begin{equation}\label{eq:hnn}
 U\coloneqq\langle H,t\mid t^{-1}at=a^\varphi\text{ for all }a\in A\rangle.
\end{equation}
The presentation in~\eqref{eq:hnn} includes all the defining relations of $H$. In particular, a homomorphism $\rho\colon H\to Q$ extends to a homomorphism from $U$ to $Q$ taking $t$ to $y\in Q$ if and only if
\[
 y^{-1}\rho(a)y=\rho(a^\varphi)\quad\text{for each }a\in A.
\]
Such an extension is unique once $y$ is specified.

Every element of $U$ can be represented by a word
\begin{equation}\label{eq:word}
 h_0t^{\varepsilon_1}h_1\cdots t^{\varepsilon_m}h_m,
\end{equation}
where $m\geq 0$, $h_0,\ldots,h_m\in H$ and $\varepsilon_i\in\{1,-1\}$ for $1\leq i\leq m$. We call the word \emph{reduced} if it contains no subword $t^{-1}at$ with $a\in A$ or $tbt^{-1}$ with $b\in B$.

\begin{britton}[{\cite[Chapter~IV, Theorem~2.1(I)]{LS}}]
The natural homomorphism from $H$ to $U$ is injective. If a word of the form~\eqref{eq:word} with $m\geq 1$ represents the identity in $U$, then it is not reduced.
\end{britton}

We henceforth regard $H$ as a subgroup of $U$ via this natural embedding.

\begin{lemma}\label{lem:intersections}
Let $U$ be as in~\eqref{eq:hnn}. A reduced word of the form~\eqref{eq:word} with $m\geq 1$ does not represent an element of $H$. Moreover,
\begin{equation}\label{eq:intersections}
 H\cap tHt^{-1}=A\quad\text{and}\quad H\cap t^{-1}Ht=B.
\end{equation}
\end{lemma}
\begin{proof}
Suppose that a reduced word of the form~\eqref{eq:word} with $m\geq 1$ represents some $h\in H$. Then
\[
 (h^{-1}h_0)t^{\varepsilon_1}h_1\cdots t^{\varepsilon_m}h_m=1.
\]
By Britton's lemma, there exists an integer $i$ with $1\leq i<m$ such that either
\[
 (\varepsilon_i,\varepsilon_{i+1})=(-1,1)\ \text{ and }\ h_i\in A,
 \qquad\text{or}\qquad
 (\varepsilon_i,\varepsilon_{i+1})=(1,-1)\ \text{ and }\ h_i\in B.
\]
In either case, the word in~\eqref{eq:word} is not reduced, a contradiction.

The defining relations give $t^{-1}At=B$, whence $A\leq H\cap tHt^{-1}$. Conversely, let $c\in H\cap tHt^{-1}$ and write $c=tht^{-1}$ with $h\in H$. Since $c\in H$, the first assertion implies that $tht^{-1}$ is not reduced. Thus $h\in B$ and $c\in tBt^{-1}=A$. This proves the first equality in~\eqref{eq:intersections}. Conjugating it by $t$ gives $t^{-1}Ht\cap H=t^{-1}At=B$.
\end{proof}

When $H$ is finite, $U$ is residually finite~\cite[Theorem~3.1]{BT}. For completeness, we give a direct proof of the following equivalent formulation using a variation of the permutation construction of Baumslag and Tretkoff~\cite[Section~2]{BT}.

\begin{lemma}\label{lem:finite}
Let $U$ be as in~\eqref{eq:hnn} with $H$ finite. For each finite subset $S$ of $U$, there exists an epimorphism $\pi$ from $U$ onto a finite group such that the restriction of $\pi$ to $S$ is injective.
\end{lemma}
\begin{proof}
We shall construct a finite subset $\Omega$ of $U$ containing $\{1\}\cup S$ and an action of $U$ on $\Omega$ under which each $s\in S$ sends $1$ to $s$.

Since $U=\langle H,t\rangle$, for each $s\in S$, we fix an expression
\[
 s=x_1x_2\cdots x_m\quad\text{for some }x_1,\ldots,x_m\in H\cup\{t,t^{-1}\},
\]
where $m=m(s)$ and the $x_i$ depend on $s$. Put $s_0=1$ and $s_i=x_1\cdots x_i$ for $1\leq i\leq m$. Thus $s_i=s_{i-1}x_i$ and $s_m=s$. Let
\[
 F=\{1\}\cup\bigcup_{s\in S}\{s_0,s_1,\ldots,s_{m(s)}\}.
\]
For instance, if the expression chosen for $s$ is $htkt^{-1}$ with $h,k\in H$, then $1,h,ht,htk$ and $htkt^{-1}$ all belong to $F$.

To ensure that right multiplication by each element of $H$ induces a permutation, set
\[
 \Omega=FH=\{fh\mid f\in F,\ h\in H\}.
\]
Then $\Omega$ is finite and $H$ acts on $\Omega$ by right multiplication. Denote by $\rho(h)$ the permutation of $\Omega$ induced by $h\in H$.

Right multiplication by $t$ need not preserve $\Omega$. We shall construct a permutation $y$ of $\Omega$ which sends $u\in\Omega$ to $ut$ whenever $ut\in\Omega$ and satisfies
\[
 y^{-1}\rho(a)y=\rho(a^\varphi)\quad\text{for each }a\in A.
\]
Equivalently, we require $\rho(a)y=y\rho(a^\varphi)$ for each $a\in A$, that is,
\begin{equation}\label{eq:compatibility}
 (ua)^y=u^y a^\varphi\quad\text{for all }u\in\Omega\text{ and }a\in A.
\end{equation}
Let $D=\{u\in\Omega\mid ut\in\Omega\}$ and put $u^y=ut$ for $u\in D$. For $u\in D$ and $a\in A$ we have $(ua)t=(ut)a^\varphi\in\Omega$. Hence $uA\subseteq D$, and right multiplication by $t$ maps $uA$ bijectively onto $(ut)B$. In particular,~\eqref{eq:compatibility} holds for $u\in D$.

Thus $D$ is a union of left cosets of $A$ and $Dt$ is a union of left cosets of $B$. Since $\Omega$ is a union of left cosets of $H$, $|D|=|Dt|$ and $|A|=|B|$, we may write
\[
 \Omega\setminus D=\bigsqcup_{j=1}^r u_jA,\qquad
 \Omega\setminus Dt=\bigsqcup_{j=1}^r w_jB.
\]
For each $j$, map $u_jA$ bijectively onto $w_jB$ by setting $(u_j b)^y=w_j b^\varphi$ for $b\in A$. This completes the definition of $y$. For $u=u_jb$ with $b\in A$ and each $a\in A$, we have
\[
 (ua)^y=(u_jba)^y=w_j(ba)^\varphi=w_jb^\varphi a^\varphi=u^y a^\varphi.
\]
Thus~\eqref{eq:compatibility} holds for all $u\in\Omega$ and $a\in A$. Hence $h\mapsto\rho(h)$ for $h\in H$ and $t\mapsto y$ define an epimorphism $\pi\colon U\to\langle\rho(H),y\rangle$.

Fix $s\in S$ and consider the products $s_0,s_1,\ldots,s_m$ defined above. We claim that $s_{i-1}^{\pi(x_i)}=s_i$ for each $i$. This follows from the definition of $\rho$ if $x_i\in H$. If $x_i=t$, then $s_{i-1}t=s_i\in\Omega$, so $s_{i-1}^y=s_i$. If $x_i=t^{-1}$, then $s_i t=s_{i-1}\in\Omega$, so $s_i^y=s_{i-1}$ and hence $s_{i-1}^{y^{-1}}=s_i$. It follows by induction that
\[
 1^{\pi(x_1)\cdots\pi(x_i)}=s_i\quad\text{for }1\leq i\leq m.
\]
In particular, $1^{\pi(s)}=s_m=s$. Thus distinct elements of $S$ induce permutations with distinct images of $1$, proving the lemma.
\end{proof}

\Needspace*{8\baselineskip}
\subsection{Coset graphs}\label{subsec:cosets}
Let $Q$ be a finite group, let $L<Q$ and let $c\in Q\setminus L$. The \emph{coset graph} $\Cos(Q,L,c)$ has as vertices the right cosets of $L$ in $Q$, with $Ly$ adjacent to $Lz$ if and only if
\[
 zy^{-1}\in LcL\cup Lc^{-1}L.
\]
In particular, the neighbours of $Ly$ are the cosets $Lc^{\varepsilon}\ell y$ with $\ell\in L$ and $\varepsilon\in\{1,-1\}$. For each $b\in Q$, let $R(b)$ denote the permutation of the set of right cosets of $L$ in $Q$ given by $Ly\mapsto Lyb$. Then $R\colon Q\to\Aut(\Cos(Q,L,c))$ is a homomorphism with kernel $\bigcap_{b\in Q}L^b$, the \emph{core} of $L$ in $Q$. We say that $L$ is \emph{core-free} in $Q$ if this kernel is trivial.

\Needspace*{13\baselineskip}
The following properties of coset graphs are standard (see~\cite[Lemmas~2.2 and~2.3]{Z} and, for the corresponding coset digraphs,~\cite[pp.~62--64]{CLP}).

\begin{lemma}\label{lem:coset}
Let $\Sigma=\Cos(Q,L,c)$, where $L$ is core-free in $Q$, and put $G=R(Q)$ and $u=L$. Then the following hold.
\begin{enumerate}[\rm (a)]
\item $\Sigma$ is connected if and only if $Q=\langle L,c\rangle$.
\item $G$ is vertex-transitive and edge-transitive on $\Sigma$, with $G_u=R(L)$. It is half-arc-transitive if and only if $c^{-1}\notin LcL$.
\item If $c^{-1}\notin LcL$, then $\Sigma$ has valency $2|L:L\cap L^c|$. The two orbits of $G_u$ on $\Sigma(u)$ are represented by $Lc$ and $Lc^{-1}$, and
\[
 G_{u,Lc}=R(L\cap L^c),\qquad G_{u,Lc^{-1}}=R(L\cap L^{c^{-1}}).
\]
\end{enumerate}
\end{lemma}

Conversely, let $\Sigma$ be a connected graph and let $G\leq\Aut(\Sigma)$ be half-arc-transitive on $\Sigma$. Let $u\in V(\Sigma)$ and choose $z\in G$ with $u^z\in\Sigma(u)$. Since the edges of $\Sigma$ are precisely the images of $\{u,u^z\}$ under $G$, the map $G_uy\mapsto u^y$ is an isomorphism from $\Cos(G,G_u,z)$ to $\Sigma$ preserving the action of $G$. Here $G_u$ is core-free in $G$ since $G$ acts faithfully and transitively on $V(\Sigma)$. In particular, Lemma~\ref{lem:coset} gives $G=\langle G_u,z\rangle$.

\Needspace*{8\baselineskip}
\subsection{Regular covers}
A \emph{covering projection} from a connected graph $\Gamma$ to a connected graph $\Sigma$ is a surjection $q\colon V(\Gamma)\to V(\Sigma)$ mapping $\Gamma(v)$ bijectively onto $\Sigma(q(v))$ for each $v\in V(\Gamma)$. An automorphism $\tilde y$ of $\Gamma$ is a \emph{lift} of $y\in\Aut(\Sigma)$ if
\[
 q(w^{\tilde y})=q(w)^y\quad\text{for all }w\in V(\Gamma).
\]
The lifts of the identity automorphism of $\Sigma$ form the \emph{group of covering transformations} of $q$. The cover is \emph{regular} if this group acts regularly on each fibre $q^{-1}(u)$, where $u\in V(\Sigma)$.

Suppose that $q$ is regular and every element of $G\leq\Aut(\Sigma)$ lifts. The group $X$ of all lifts of elements of $G$ is called the \emph{lift} of $G$. Since $q$ is surjective, each $y\in X$ lifts a unique element $\lambda(y)\in G$. The resulting map $\lambda\colon X\to G$ is an epimorphism whose kernel is the group of covering transformations~\cite[Section~2.2 and Lemma~1]{PS}.

We record three standard properties of regular covers. Part (a) follows from Djokovi\'c's lifting theorem~\cite[Theorem~3]{D} applied to vertices and arcs. Part (b) follows from~\cite[Theorems~2 and~3]{D} and the uniqueness of a lift once the image of a vertex is prescribed~\cite[Proposition~5.2]{MNS}. For (c), see Hoory~\cite[p.~10, proof of Lemma~4.2]{Ho}.

\begin{lemma}\label{lem:lift}
With the above notation, let $v\in V(\Gamma)$ and $u=q(v)$.
\begin{enumerate}[\rm (a)]
\item If $G$ is half-arc-transitive on $\Sigma$, then $X$ is half-arc-transitive on $\Gamma$.
\item The restriction $\lambda_v\colon X_v\to G_u$ of $\lambda$ is an isomorphism, and
\[
 \lambda_v(X_{v,w})=G_{u,q(w)}\quad\text{for each }w\in\Gamma(v).
\]
\item If $\Sigma$ contains a cycle, then the girth of $\Gamma$ is at least that of $\Sigma$.
\end{enumerate}
\end{lemma}

Poto\v{c}nik and Spiga~\cite[Theorem~9]{PS} proved that the lift of $G$ can be made the full automorphism group of a finite regular cover when $G$ is arc-transitive, the valency is at least $3$ and the local action of $G$ is strongly graph-restrictive. They conjectured that it suffices for $\Aut(\Sigma)$ to act faithfully on the integral cycle space of $\Sigma$ and pointed out the relevance of this conjecture to vertex stabilizers of $4$-valent half-arc-transitive graphs~\cite[Conjecture~11 and p.~3788]{PS}.

In a major advance, Spiga~\cite[Theorem~1.1]{S} recently proved the conjecture for all connected graphs of minimum valency at least $2$ other than cycles. His theorem imposes no restriction on the action of $G$ and thus applies to half-arc-transitive groups in every even valency at least $4$. The following special case is the key to the proof of Theorem~\ref{thm:realization}.

\Needspace*{10\baselineskip}
\begin{theorem}[\cite{S}, Theorem~1.1]\label{thm:spiga}
Let $\Sigma$ be a connected graph of minimum valency at least $3$, let $G\leq\Aut(\Sigma)$ and let $p$ be an odd prime. Then there exists a connected regular cover $q\colon\Gamma\to\Sigma$ such that every element of $G$ lifts and every automorphism of $\Gamma$ is a lift of an element of $G$. Moreover, the group of covering transformations is a $p$-group.
\end{theorem}

In~\cite[Theorem~1.1]{S}, the base graph must be finite and connected, with no semiedges, minimum valency at least $2$ and cycle rank at least $2$. Here $\Sigma$ is finite and simple by convention, so it has no semiedges. It is connected by hypothesis. Since $\Sigma$ has minimum valency at least $3$, the handshaking lemma gives $2|E(\Sigma)|\geq 3|V(\Sigma)|$. Hence the cycle rank satisfies
\[
 \beta(\Sigma)=|E(\Sigma)|-|V(\Sigma)|+1
 \geq \frac{|V(\Sigma)|}{2}+1\geq 2.
\]

\Needspace*{10\baselineskip}
\section{Proofs of the main results}\label{sec:proof}

We first prove the analogue of Theorem~\ref{thm:realization} for a half-arc-transitive subgroup of the automorphism group of a graph.

\begin{lemma}\label{lem:graph}
Let $k$, $H$, $A$, $B$ and $\varphi$ be as in Theorem~\textup{\ref{thm:main}(c)}, and let $g\geq 3$ be an integer. Then there exist a connected $2k$-valent graph $\Sigma$ of girth greater than $g$ and a half-arc-transitive subgroup $G$ of $\Aut(\Sigma)$ with the following property. For some $u\in V(\Sigma)$ and $z\in G$ with $u^z\in\Sigma(u)$, there is an isomorphism $\eta\colon H\to G_u$ such that
\begin{equation}\label{eq:base}
 \eta(A)=G_{u,u^{z^{-1}}},\qquad \eta(B)=G_{u,u^z},\qquad
 z^{-1}\eta(a)z=\eta(a^\varphi)\quad\text{for each }a\in A.
\end{equation}
\end{lemma}
\begin{proof}
Let $U$ be as in~\eqref{eq:hnn} and let $S$ be the set of elements of $U$ represented by words of the form~\eqref{eq:word} with $0\leq m\leq g$. Since $H$ is finite, so is $S$. By Lemma~\ref{lem:finite}, there exists an epimorphism $\pi\colon U\to Q$ onto a finite group $Q$ which is injective on $S$. Put $L=\pi(H)$ and $c=\pi(t)$. Then $Q=\langle L,c\rangle$ and $\pi$ maps $H$ isomorphically onto $L$.

Since $S$ contains $H$, $tHt^{-1}$ and $t^{-1}Ht$, the injectivity of $\pi$ on $S$ and~\eqref{eq:intersections} give
\begin{equation}\label{eq:finite-intersections}
 L\cap cLc^{-1}=\pi(A)\quad\text{and}\quad L\cap c^{-1}Lc=\pi(B).
\end{equation}
The homomorphism from $U$ to $\Z$ sending $t$ to $1$ and each element of $H$ to $0$ shows that $t\notin H$ and $t^{-1}\notin HtH$. As $H\cup HtH\cup\{t^{-1}\}\subseteq S$, we have $c\notin L$ and $c^{-1}\notin LcL$.

Let $C$ be the core of $L$ in $Q$. Then $C\leq L\cap cLc^{-1}=\pi(A)$. Hence there is a unique subgroup $N$ of $A$ with $\pi(N)=C$. Since $C\unlhd Q$ and $\pi$ is injective on $H$, we have $N\unlhd H$. Moreover,
\[
 \pi(N^\varphi)=c^{-1}\pi(N)c=c^{-1}Cc=C=\pi(N).
\]
It follows that $N^\varphi=N$, so $N=1$ by the hypothesis on $\varphi$. Thus $L$ is core-free in $Q$.

Let $\Sigma=\Cos(Q,L,c)$ and let $R$ be the right multiplication action defined in Section~\ref{subsec:cosets}. By Lemma~\ref{lem:coset}, $\Sigma$ is connected, $G\coloneqq R(Q)$ is half-arc-transitive on $\Sigma$ and the valency of $\Sigma$ is $2|L:\pi(B)|=2k$. Put $u=L$ and $z=R(c)$. Then $u^z=Lc$ is adjacent to $u$, and the map
\[
 \eta\colon H\longrightarrow G_u,\qquad h\longmapsto R(\pi(h))
\]
is an isomorphism. The first two equalities in~\eqref{eq:base} follow from Lemma~\textup{\ref{lem:coset}(c)} and~\eqref{eq:finite-intersections}. The last follows by applying $\pi$ and then $R$ to $t^{-1}at=a^\varphi$.

It remains to show that the girth of $\Sigma$ is greater than $g$. Suppose to the contrary that $\Sigma$ contains a cycle of length $m\leq g$. Let $v_0,v_1,\ldots,v_m=v_0$ be the successive vertices of this cycle. By vertex-transitivity, we may assume that $v_0=L$. We shall choose $y_0,y_1,\ldots,y_m\in Q$ recursively so that $v_i=Ly_i$ for $0\leq i\leq m$. Set $y_0=1$. For $1\leq i\leq m$, once $y_{i-1}$ has been chosen, the adjacency rule for $\Cos(Q,L,c)$ and the equality $L=\pi(H)$ allow us to take
\[
 y_i=c^{\varepsilon_i}\pi(h_i)y_{i-1}\quad\text{for some }h_i\in H\text{ and }\varepsilon_i\in\{1,-1\}.
\]
As $Ly_m=v_m=v_0=L$, we have $y_m\in L$. Consider the word
\[
 w=t^{\varepsilon_m}h_m\cdots t^{\varepsilon_2}h_2t^{\varepsilon_1}h_1.
\]
Then $w$ represents an element of $S$ and $\pi(w)=y_m\in\pi(H)$. Since $H\subseteq S$ and $\pi$ is injective on $S$, the word $w$ represents an element of $H$. By Lemma~\ref{lem:intersections}, $w$ is not reduced. Thus for some $2\leq i\leq m$, the subword $t^{\varepsilon_i}h_i t^{\varepsilon_{i-1}}$ is of the form $t^{-1}at$ with $a\in A$ or $tbt^{-1}$ with $b\in B$. In either case, the subword represents an element of $H$ by~\eqref{eq:hnn}. Thus
\[
 c^{\varepsilon_i}\pi(h_i)c^{\varepsilon_{i-1}}
 =\pi\bigl(t^{\varepsilon_i}h_i t^{\varepsilon_{i-1}}\bigr)\in L.
\]
Since $\pi(h_{i-1})\in L$, we obtain
\[
 Ly_i=Lc^{\varepsilon_i}\pi(h_i)c^{\varepsilon_{i-1}}\pi(h_{i-1})y_{i-2}=Ly_{i-2},
\]
contrary to the fact that $v_{i-2}$ and $v_i$ are distinct vertices of the cycle.
\end{proof}

\begin{proof}[Proof of Theorem~\textup{\ref{thm:realization}}]
Take $\Sigma$, $G$, $u$, $z$ and $\eta$ as in Lemma~\ref{lem:graph}. Since $\Sigma$ has valency $2k\geq 4$, Theorem~\ref{thm:spiga} gives a connected regular cover $q\colon\Gamma\to\Sigma$ such that $X=\Aut(\Gamma)$ is the lift of $G$. Thus $\Gamma$ has valency $2k$. By Lemma~\textup{\ref{lem:lift}(a)} and (c), it is half-arc-transitive and has girth greater than $g$.

We now choose $v$, $\theta$ and $x$ so that the first two equalities in~\eqref{eq:realization} hold. Let $\lambda\colon X\to G$ be the projection and fix $v\in q^{-1}(u)$. By Lemma~\textup{\ref{lem:lift}(b)}, the restriction $\lambda_v\colon X_v\to G_u$ is an isomorphism. Define
\[
 \theta\colon H\longrightarrow X_v,\qquad
 \theta(h)=\lambda_v^{-1}(\eta(h)).
\]
Let $w$ be the unique neighbour of $v$ above $u^z$. Since $q(v)^z=q(w)$, we may choose a lift $x$ of $z$ with $v^x=w$ by~\cite[Theorem~2]{D}. Then $q(v^{x^{-1}})=u^{z^{-1}}$. Applying Lemma~\textup{\ref{lem:lift}(b)} to the neighbours $v^{x^{-1}}$ and $v^x$ of $v$ gives
\[
 \lambda_v(X_{v,v^{x^{-1}}})=G_{u,u^{z^{-1}}}=\eta(A),\qquad
 \lambda_v(X_{v,v^x})=G_{u,u^z}=\eta(B).
\]
Applying $\lambda_v^{-1}$ gives $\theta(A)=X_{v,v^{x^{-1}}}$ and $\theta(B)=X_{v,v^x}$.

It remains to verify the conjugation identity in~\eqref{eq:realization}. Let $a\in A$. Since $\theta(a)$ fixes $v^{x^{-1}}$, the element $x^{-1}\theta(a)x$ fixes $v$. Thus both $x^{-1}\theta(a)x$ and $\theta(a^\varphi)$ belong to $X_v$. By~\eqref{eq:base},
\[
 \lambda_v(x^{-1}\theta(a)x)
 =\lambda(x)^{-1}\lambda_v(\theta(a))\lambda(x)
 =z^{-1}\eta(a)z=\eta(a^\varphi)=\lambda_v(\theta(a^\varphi)).
\]
Since $\lambda_v$ is injective, $x^{-1}\theta(a)x=\theta(a^\varphi)$.
\end{proof}

\Needspace*{13\baselineskip}
\begin{proof}[Proof of Theorem~\textup{\ref{thm:main}}]
Taking $G=\Aut(\Gamma)$ gives (a)$\Rightarrow$(b), and Theorem~\ref{thm:realization} gives (c)$\Rightarrow$(a).

Suppose that (b) holds and choose an isomorphism $\eta\colon H\to G_v$. Take $z\in G$ with $v^z\in\Gamma(v)$. By the coset description in Section~\ref{subsec:cosets}, $G=\langle G_v,z\rangle$ and the two orbits of $G_v$ on $\Gamma(v)$ are represented by $v^{z^{-1}}$ and $v^z$, each of length $k$. Put
\[
 A=\eta^{-1}(G_{v,v^{z^{-1}}}),\qquad B=\eta^{-1}(G_{v,v^z}).
\]
Then $|H:A|=|H:B|=k$. Since $G_{v,v^{z^{-1}}}^{\,z}=G_{v,v^z}$, the rule
\[
 a^\varphi=\eta^{-1}(z^{-1}\eta(a)z)\quad\text{for each }a\in A
\]
defines an isomorphism $\varphi\colon A\to B$. If $N\leq A$, $N\unlhd H$ and $N^\varphi=N$, then $\eta(N)$ is normalized by $G_v$ and $z$, and hence is normal in $G$. As $G_v$ is core-free in $G$, we obtain $\eta(N)=1$ and consequently $N=1$. This proves (c).
\end{proof}

\Needspace*{8\baselineskip}
\begin{proof}[Proof of Theorem~\textup{\ref{thm:every-group}} and Corollary~\textup{\ref{cor:all-groups}}]
Let $H$ be a nontrivial finite group. Take $k=|H|$, $A=B=1$ and let $\varphi$ be the identity map on the trivial group. Then condition~\textup{(c)} of Theorem~\ref{thm:main} holds, so $H$ is a $2|H|$-HAT-stabilizer, proving Theorem~\ref{thm:every-group}.

If $H$ is a $2k$-HAT-stabilizer, then $H$ has a subgroup of index $k$ by Theorem~\textup{\ref{thm:main}(c)}, so $2k\leq 2|H|$. For the above choice of $A$, $B$ and $\varphi$, Theorem~\ref{thm:realization} gives graphs of valency $2|H|$ and arbitrarily large girth. For each vertex $v$ of such a graph $\Gamma$, the group $\Aut(\Gamma)_v$ has order $|H|$ and hence acts regularly on each of its two orbits of length $|H|$ on $\Gamma(v)$.
\end{proof}

Let $H$ be a finite group with two prescribed transitive actions of the same degree. Can $H$ be realized as the stabilizer of a vertex $v$ in a connected half-arc-transitive graph $\Gamma$ so that $H$ acts on its two orbits on $\Gamma(v)$ in the prescribed ways?

\Needspace*{11\baselineskip}
Corollary~\ref{cor:actions} answers this question when at least one of the two actions is faithful. Recall that two $H$-sets $\Delta$ and $\Omega$ are \emph{isomorphic} if there is a bijection $f\colon\Delta\to\Omega$ such that $f(\delta^h)=f(\delta)^h$ for all $\delta\in\Delta$ and $h\in H$.

\begin{corollary}\label{cor:actions}
Let $H$ be a finite group acting transitively on each of two sets $\Omega_1$ and $\Omega_2$ of size $k\geq 2$. Suppose that $H$ acts faithfully on $\Omega_1$. For $\alpha_i\in\Omega_i$, $i=1,2$, the following statements are equivalent.
\begin{enumerate}[\rm (a)]
\item There exist a connected $2k$-valent half-arc-transitive graph $\Gamma$, a vertex $v\in V(\Gamma)$ and an isomorphism $\theta\colon H\to\Aut(\Gamma)_v$ such that the two orbits of $\Aut(\Gamma)_v$ on $\Gamma(v)$ are isomorphic to $\Omega_1$ and $\Omega_2$ as $H$-sets, where each $h\in H$ acts on both orbits as $\theta(h)$.
\item $H_{\alpha_1}\cong H_{\alpha_2}$.
\end{enumerate}
Moreover, if {\rm (b)} holds, then $\Gamma$ can be chosen to have arbitrarily large girth.
\end{corollary}
\begin{proof}
Suppose that (a) holds. Put $X=\Aut(\Gamma)$ and choose $x\in X$ with $v^x\in\Gamma(v)$. By Section~\ref{subsec:cosets}, $v^{x^{-1}}$ and $v^x$ represent the two $X_v$-orbits on $\Gamma(v)$. Since $X_{v,v^{x^{-1}}}^{\,x}=X_{v,v^x}$, their stabilizers in $X_v$ are isomorphic. Hence so are their preimages under $\theta$. As point stabilizers in each transitive $H$-set are conjugate in $H$, we obtain (b).

Conversely, suppose that (b) holds. Let $A=H_{\alpha_1}$, $B=H_{\alpha_2}$ and take any isomorphism $\varphi\colon A\to B$. As $H$ acts faithfully and transitively on $\Omega_1$, the only normal subgroup of $H$ contained in $A$ is $1$. Hence $A$, $B$ and $\varphi$ satisfy condition~\textup{(c)} of Theorem~\ref{thm:main}. The result now follows from Theorem~\ref{thm:realization} since $\Omega_1$ and $\Omega_2$ are isomorphic to the right coset spaces of $A$ and $B$ in $H$, respectively.
\end{proof}

\Needspace*{10\baselineskip}
The following example shows that the stabilizer of a vertex $v$ of a half-arc-transitive graph $\Gamma$ may act faithfully on one of its two orbits on $\Gamma(v)$ and have a nontrivial kernel on the other. In this case the two induced permutation groups have different orders.

\begin{example}
Let $H=D_8$ be the dihedral group of order $8$ acting on the vertices of a square. Let $A$ be the stabilizer of a vertex and $B=Z(H)$. Then $A\cong B\cong C_2$. The action of $H$ on the vertices of the square is faithful, whereas its action on the right cosets of $B$ induces the regular permutation group $H/B\cong C_2\times C_2$. By Corollary~\ref{cor:actions}, there exist connected $8$-valent half-arc-transitive graphs of arbitrarily large girth with vertex stabilizer $D_8$ inducing these two permutation groups on its two orbits of length $4$.
\end{example}

\section*{Declaration on the use of generative AI}
The author used ChatGPT-6.3 Astra to assist in preparing this manuscript. In particular, ChatGPT drew the author's attention to the connection between HNN extensions and the problem of characterizing vertex stabilizers of half-arc-transitive graphs. This observation was crucial to the development of the proof. The author takes full responsibility for the mathematical content and the final text.


\begin{thebibliography}{99}
\bibitem{BT} B. Baumslag and M. Tretkoff, \href{https://doi.org/10.1080/00927877808822240}{Residually finite HNN extensions}, Comm. Algebra 6 (1978) 179--194.
\bibitem{Bo} I.~Z. Bouwer, Vertex and edge transitive, but not 1-transitive, graphs, Canad. Math. Bull. 13 (1970) 231--237.
\bibitem{CLP} M. Conder, P. Lorimer and C. Praeger, Constructions for arc-transitive digraphs, J. Austral. Math. Soc. Ser. A 59 (1995) 61--80.
\bibitem{CPS} M.~D.~E. Conder, P. Poto\v{c}nik and P. \v{S}parl, Some recent discoveries about half-arc-transitive graphs, Ars Math. Contemp. 8 (2015) 149--162.
\bibitem{D} D.~\v{Z}. Djokovi\'c, \href{https://doi.org/10.1016/0095-8956(74)90070-7}{Automorphisms of graphs and coverings}, J. Combin. Theory Ser. B 16 (1974) 243--247.
\bibitem{Ho} S. Hoory, On the girth of graph lifts, \href{https://arxiv.org/abs/2401.01238v3}{arXiv:2401.01238v3}, 2026.
\bibitem{LS} R.~C. Lyndon and P.~E. Schupp, Combinatorial Group Theory, Springer, Berlin, 1977.
\bibitem{MNS} A. Malni\v{c}, R. Nedela and M. \v{S}koviera, \href{https://doi.org/10.1006/eujc.2000.0390}{Lifting graph automorphisms by voltage assignments}, European J. Combin. 21 (2000) 927--947.
\bibitem{M98} D. Maru\v{s}i\v{c}, Recent developments in half-transitive graphs, Discrete Math. 182 (1998) 219--231.
\bibitem{MN} D. Maru\v{s}i\v{c} and R. Nedela, On the point stabilizers of transitive groups with non-self-paired suborbits of length 2, J. Group Theory 4 (2001) 19--43.
\bibitem{NS} R. Nedela and J. \v{S}ir\'a\v{n}, Half-arc-transitive graphs of arbitrarily large girth, Art Discrete Appl. Math. 7 (2024) \#P2.03.
\bibitem{PS} P. Poto\v{c}nik and P. Spiga, Lifting a prescribed group of automorphisms of graphs, Proc. Amer. Math. Soc. 147 (2019) 3787--3796.
\bibitem{RS} A. Ramos Rivera and P. \v{S}parl, The classification of half-arc-transitive generalizations of Bouwer graphs, European J. Combin. 64 (2017) 88--112.
\bibitem{S} P. Spiga, Finite regular covers with prescribed automorphism groups, \href{https://arxiv.org/abs/2612.21631}{arXiv:2612.21631v1}, 2026.
\bibitem{SX} P. Spiga and B. Xia, Constructing infinitely many half-arc-transitive covers of tetravalent graphs, J. Combin. Theory Ser. A 180 (2021) 105406.
\bibitem{T} W.~T. Tutte, Connectivity in Graphs, University of Toronto Press, Toronto, 1966.
\bibitem{XZZ} B. Xia, Z. Zhang and S. Zhou, Determining the vertex stabilizers of 4-valent half-arc-transitive graphs, J. Algebra 688 (2026) 307--343.
\bibitem{Z} J.-X. Zhou, On tetravalent half-arc-transitive graphs, \href{https://arxiv.org/abs/2508.21336}{arXiv:2508.21336}, 2025.
\end{thebibliography}
\end{document}